\documentclass{amsart}

\usepackage{graphicx,tikz,amssymb,mathtools,tabularx}
\usetikzlibrary{arrows,calc}
\usepackage[justification=centering]{caption}

\newcommand{\bob}{Builder}
\newcommand{\alice}{Algorithm}

\newtheorem{theorem}{Theorem}[section]

\newtheorem{corr}[theorem]{Corollary}

\author{Israel R. Curbelo}
\email{israel.curbelo@kean.edu}

\address{Department of Mathematical Sciences, Kean University, Union, NJ 07083}

\title[Improved asymptotic lower bound for online unit interval coloring]{Improved asymptotic lower bound for online unit interval coloring}

\begin{document}

\begin{abstract}
We study the online coloring of unit intervals. Each round, \bob\ presents a unit interval and \alice\ immediately assigns it a permanent color distinct from previously presented intervals that intersect it. Let $R(\omega)$ denote the maximum number of colors that \bob\ can force \alice\ to use while maintaining clique number at most $\omega$.  In 1988, Chrobak and \'{S}lusarek showed that $R(\omega)\leq2\omega -1$. In 2005, Epstein and Levy showed that $R(\omega)\geq\lfloor{3\omega/2\rfloor}$. In 2022, Bir\'o and Curbelo improved this to $\lceil3\omega/2\rceil$ for $\omega\geq2$. In this paper, we prove that 
\[R(\omega)\geq\left\lfloor\frac{8\omega+1}{5}\right\rfloor,\] providing the first improvement to either asymptotic bound since 2005.
\end{abstract}

\maketitle

\section{Introduction}


An online graph coloring algorithm $A$ receives a graph $G$ in the
order of its vertices $v_1,\ldots,v_n$ and constructs an online
coloring. As each vertex is presented, $A$ must immediately and
irrevocably assign it a color distinct from those assigned to its
previously presented neighbors. The simplest online coloring algorithm
is the greedy algorithm, First-Fit, which assigns each vertex the
smallest positive integer not assigned to any of these neighbors.

The performance of an algorithm $A$ on a graph $G$ is measured with
respect to the chromatic number $\chi(G)$, the number of colors needed
by an optimal off-line algorithm. Let $\chi_A(G)$ be the maximum number
of colors used by $A$ over all orderings of the vertices of $G$ and,
when a representation is given, over all allowed representations of $G$.
An online coloring algorithm $A$ is \emph{asymptotically
$\rho$-competitive} if there is a constant $\beta$ such that
$\chi_A(G)\leq \rho\chi(G)+\beta$ for every graph $G$ in the class
under consideration. If we can take $\beta=0$, then $A$ is
\emph{strictly $\rho$-competitive}. In each case, the competitive
ratio is the infimum of all such $\rho$. Unless otherwise specified,
we refer to the asymptotic competitive ratio.

The online coloring problem for the class of interval graphs was
solved in 1981 when Kierstead and Trotter~\cite{kie-tro-81} constructed an
online algorithm with competitive ratio~$3$ and proved that no
online algorithm could have a better competitive ratio. In 1988,
Chrobak and \'Slusarek~\cite{chr-slu-88} proved the same result when the
graph is presented with its interval representation. For comparison,
Kierstead, Smith, and Trotter~\cite{kie-smi-16} showed that the competitive
ratio of First-Fit on interval graphs is at least~$5$. In a recent
preprint, Maghrebi~\cite{mag-26} gives an upper bound of $3+2\sqrt{2}$.

Chrobak and \'Slusarek~\cite{chr-slu-88} also considered the problem
restricted to unit interval graphs with known representation.
They showed that First-Fit has a competitive ratio of~$2$, whether
or not the representation is given. In 2008,
Micek~\cite{mic-08} showed that no online algorithm can do better
than First-Fit if the graph is presented without a representation.
Naturally, this leads us to ask whether knowledge of the unit interval
representation allows for a better online algorithm.

We view the problem as a game between Builder, who presents the unit
intervals, and Algorithm, who colors them. Let $R(\omega)$ denote the
maximum number of colors that Builder can force Algorithm to use while
maintaining clique number at most $\omega$. In 2005, Epstein and
Levy~\cite{eps-lev-05} presented a strategy for Builder that forces Algorithm
to use at least $3k$ colors on a graph of clique number $2k$. Hence,
they showed that no online algorithm has competitive ratio less than
$3/2$. In 2008, Micek~\cite[p.~63]{mic-08}
expressed the belief that this strategy did not exploit the full power
of Builder. In 2012, Bosek et al.~\cite{survey} asked for the value of this game
for both unit and proper interval representations in the first open
problem of their survey.%
\footnote{In the setting of partially ordered sets, this problem is
equivalent to the online chain partitioning problem on semi-orders
presented with representation. We refer the reader to~\cite{survey}
for a comprehensive overview.}

For unit interval representations, Bir\'o and Curbelo~\cite{bir-cur-24}
improved the lower bound on $R(\omega)$ from
$\lfloor 3\omega/2\rfloor$ to $\lceil 3\omega/2\rceil$ for
$\omega\geq 2$. In particular, they showed that $R(3)=5$, giving a lower bound of
$5/3$ on the strict competitive ratio. In 2025, Curbelo and Malko~\cite{cur-mal-25} showed
that with a proper interval representation, Builder can force $7$
colors on a unit interval graph of clique number~$4$.

In this paper, we improve the asymptotic lower bound for unit interval
coloring from $3/2$ to $8/5$, providing the first improvement to the
multiplicative constant since 2005. In particular, we construct a
strategy for Builder that forces Algorithm to use at least $8k$ colors
on a unit interval graph of clique number at most $5k$. More generally,
we prove the following.

\begin{theorem}\label{thm:unit-lower-bound}
For every positive integer $\omega$, Builder has a strategy that
forces any online algorithm to use at least
$\lfloor(8\omega+1)/5\rfloor$ colors on a unit interval graph of
clique number at most $\omega$ presented with its unit interval
representation.
\end{theorem}

\begin{corr}\label{cor:unit-ratio}
There is no online algorithm with asymptotic competitive ratio
less than $8/5$ for coloring unit intervals.
\end{corr}

\section{Preliminaries}

Each round, \bob\ presents a point $x\in\mathbb{R}$ representing the closed interval $I_x=[x,x+1]$. Hence, two intervals $I_x$ and $I_y$ intersect if and only if $|x-y|\leq1$, in which case we say that points $x$ and $y$ are \emph{adjacent}. \bob\ must ensure that the clique number of the resulting intersection graph remains at most $\omega$. \alice\ immediately assigns the point $x$ a color $c_x\in \mathbb{N}$ so that if $y$ is a previously presented point and $|x-y|\leq1$, then $c_x\neq c_y$. That is, intersecting intervals cannot be assigned the same color. 


\subsection{Columns}
We initialize the interval $(l,r)=({1}/{8},{1}/{4})$. We say that \bob\ presents a point in \emph{column} $u$ for $u\in\mathbb{Z}$ to mean that \bob\ presents the point $u+(l+r)/2$. Each round, after \alice\ assigns a color to the newly presented point, \bob\ labels the point either \emph{left} or \emph{right}. If \bob\ labels the point left, then we update $l$ by $l\leftarrow (l+r)/2$, and if \bob\ labels the point right, then we update $r$ by $r\leftarrow (l+r)/2$.

\subsection{Separation Strategy}
Note that points in the same column form a clique, meaning that they must all be assigned distinct colors by \alice. By strategically labeling each point left or right, \bob\ can incorporate the separation strategy used in \cite{eps-lev-05,bir-cur-24}. The strategy ensures that for a given set of colors $C$ and constant $u$, \bob\ can present a set $P$ of points in column $u$ so that $c_x\in C$ whenever $x<u+(l+r)/2$ and $c_x\notin C$ whenever $x>u+(l+r)/2$, where $(l,r)$ is the updated interval immediately after presenting all points in $P$.

In particular, a point in column $u$ labeled left is
adjacent to all subsequently presented points in column
$u-1$ and none in column $u+1$. Similarly, a point labeled
right is adjacent to all subsequently presented points in
column $u+1$ and none in column $u-1$.

\section{Proof of main theorem}
The strategy consists of seven phases. Let $P_i$ and $C_i$ denote the set of points presented by \bob\ in Phase $i$ and the set of colors assigned to them by \alice, respectively. Superscripts $L$ and $R$ indicate the corresponding sets for points
labeled left and right, respectively. 

The case $\omega=1$ is immediate. For $\omega\geq 2$, let
\[
    b=\left\lfloor\frac{3\omega+1}{5}\right\rfloor,
    \qquad a=\omega-b,
    \qquad c=b-a,
    \qquad d=\left\lfloor\frac{a}{2}\right\rfloor.
\]
Then $0\leq c\leq\lceil a/2\rceil$ since $5b\leq 3\omega+1$.
In particular, $d+c\leq a$, $2d\leq a$ and $c\leq d+1$.
Notice that $(a,b,c,d)=(2k,3k,k,k)$ when $\omega=5k$.

\begin{figure}
    \centering
\ifvmode\noindent\fi
\begingroup
\providecommand{\IntervalStyle}{4}%
\providecommand{\IntervalH}{0.30}
\definecolor{plotink}{HTML}{142F41}%
\definecolor{plotaxis}{HTML}{627383}%
\definecolor{quietfill}{HTML}{EFF3F6}%
\definecolor{quietedge}{HTML}{94A6B3}%
\definecolor{nearfill}{HTML}{A8DED7}%
\definecolor{nearedge}{HTML}{398982}%
\definecolor{focusfill}{HTML}{095967}%
\definecolor{focusedge}{HTML}{064553}%
\definecolor{stage1}{HTML}{F5D6A0}%
\definecolor{stage2}{HTML}{B4D4EF}%
\definecolor{stage3}{HTML}{EBAE95}%
\definecolor{stage4}{HTML}{CFC4E8}%
\definecolor{stage5}{HTML}{A8DDD1}%
\definecolor{stage6}{HTML}{EEC1CE}%
\definecolor{stage7}{HTML}{CDDF9F}%
\begin{tikzpicture}[x=1.9cm,y=1.02cm,
    axis/.style={line width=.36pt,draw=plotaxis},
    tickname/.style={font=\small,text=plotink!82!white,inner sep=2pt},
    quiet/.style={fill=quietfill,draw=quietedge},
    near/.style={fill=nearfill,draw=nearedge},
    focus/.style={fill=focusfill,draw=focusedge},
    L/.style={fill=black!7,draw=black!64},
    R/.style={fill=black!27,draw=black!73},
    N/.style={fill=white,draw=black!84}]
  \ifnum\IntervalStyle=3
    \colorlet{plotink}{black}\colorlet{plotaxis}{black!64}
  \fi
  \def\gap{0.043}
  \pgfmathsetmacro{\splitY}{2-\IntervalH}
  \newcommand{\unitband}[7]{%
    \pgfmathsetmacro{\insetY}{min(\gap,0.1*(#3-#2))}
    \def\labelink{plotink}
    \ifcase\IntervalStyle\or
      \tikzset{paint/.style={#6}}
      \ifnum#4=7 \def\labelink{white}\fi
    \or
      \tikzset{paint/.style={fill=stage#4,draw=stage#4!57!plotink}}
    \or
      \tikzset{paint/.style={#7}}
    \or
      \tikzset{paint/.style={fill=stage#4,draw=stage#4!59!plotink}}
    \fi
    \def\bandrect{(#1,{#2+\insetY}) rectangle ({#1+1},{#3-\insetY})}
    \path[paint,line width=.45pt,line join=miter] \bandrect;
    \ifnum\IntervalStyle=4
      \def\bandrole{#6}\def\backrole{quiet}
      \ifx\bandrole\backrole\else
        \begin{scope}
          \clip \bandrect;
          \draw[draw=plotink,line width=2.5pt] \bandrect;
        \end{scope}
      \fi
    \fi
    \pgfmathsetmacro{\labelscale}{min(1,1.9*(#3-#2))}
    \node[anchor=center,inner sep=0pt,scale=\labelscale,text=\labelink]
      at ({#1+0.5},{(#2+#3)/2}) {$#5$};}
  \draw[axis] (-.13,0) -- (-.13,5);
  \draw[axis] (0,-.17) -- (5.47,-.17);
  \foreach \j/\lab in {0/0,1/c=d=k,2/a=2k,3/b=3k,4/4k,5/\omega=5k}
    \draw[axis] (-.13,\j) -- ++(-.048,0) node[tickname,left] {$\lab$};
  \foreach \i in {0,1,2,3,4}
    \draw[axis] (\i,-.17) -- ++(0,-.093) node[tickname,below] {$\i$};

  \unitband{1.5}{0}{2}{1}{C_1}{near}{N}
  \unitband{0.47}{0}{3}{2}{C_2^R}{near}{R}
  \unitband{0.025}{3}{5}{2}{C_2^L}{quiet}{L}
  \unitband{3.072}{0}{1}{3}{C_3}{quiet}{L}
  \unitband{4.1245}{0}{1}{4}{C_4^L}{quiet}{L}
  \unitband{4.4315}{1}{5}{4}{C_4^R}{quiet}{R}
  \ifdim\IntervalH pt<1pt
    \unitband{3.175}{1}{\splitY}{5}{C_5^L}{quiet}{L}
    \draw[axis] (3.08,{1+\insetY}) -- (3.08,{\splitY-\insetY})
      node[midway,left=1.2pt,font=\small,inner sep=1pt,text=plotink] {$c-h$};
    \foreach \yy in {1+\insetY,\splitY-\insetY}
      \draw[axis] (3.053,{\yy}) -- (3.107,{\yy});
  \fi
  \unitband{3.384}{\splitY}{5}{5}{C_5^R}{quiet}{R}
  \unitband{2.23}{2}{3}{6}{C_6^L}{near}{L}
  \unitband{2.3375}{3}{5}{6}{C_6^R}{quiet}{R}
  \unitband{1.2925}{3}{5}{7}{C_7}{focus}{N}
\end{tikzpicture}%
\endgroup%
    \caption{Builder's strategy for forcing $\lfloor(8\omega+1)/5\rfloor$ colors when $\omega=5k$.}
    \label{fig:strategy}
\end{figure}
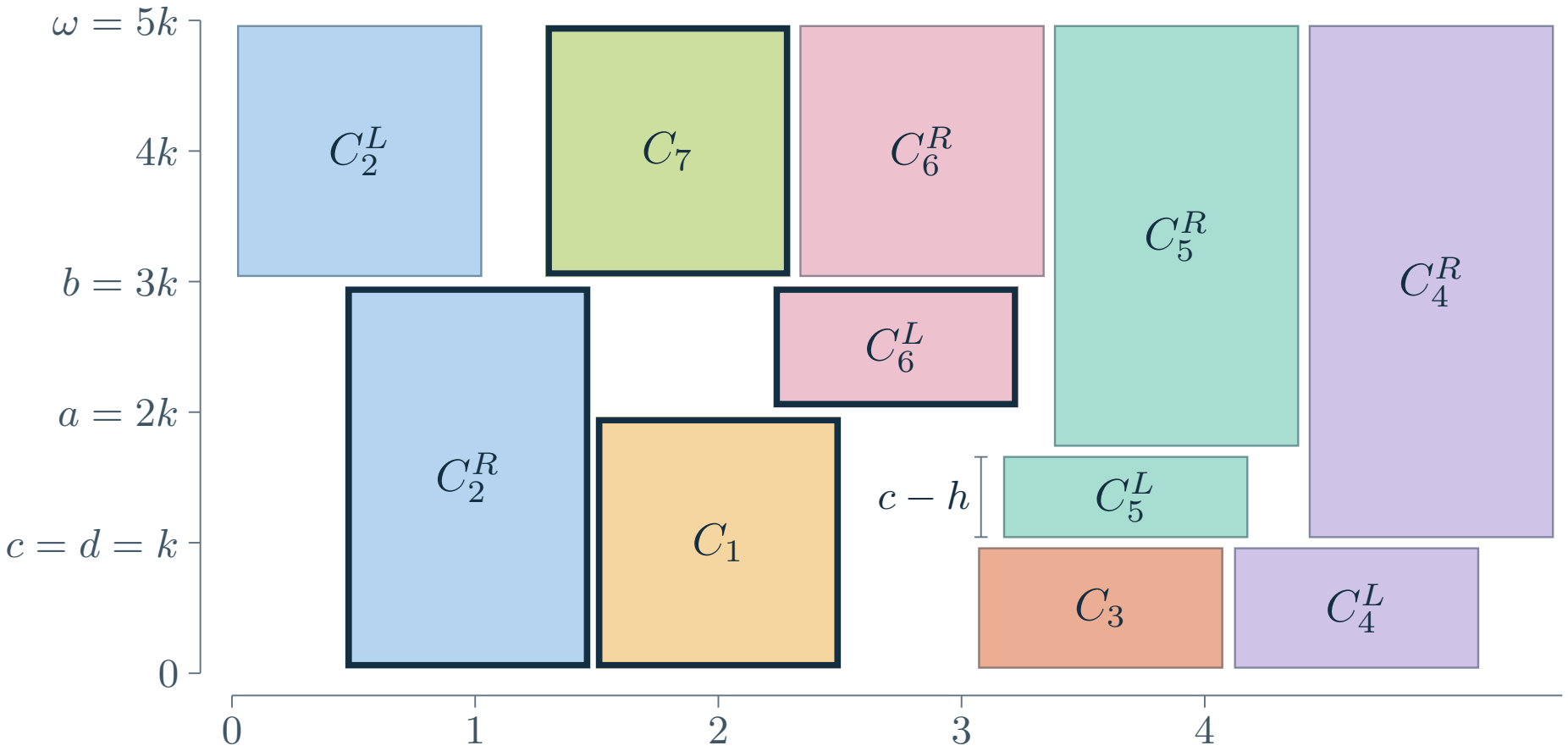

\subsection*{Phase I (3/2)}
\bob\ presents $a$ points, each equal to $3/2$.

\subsection*{Phase II (column 0)}
\bob\ presents $\omega$ points in column $0$, labeling the first $b$ points assigned colors not in $C_1$ right and all other points left. Note that $C_2^R\cap C_1=\emptyset$.


\subsection*{Phase III (column 3)}
\bob\ presents $d$ points in column $3$, labeling all points left. Let $h=|C_2^R\cap C_3|$.

\subsection*{Phase IV (column 4)}
\bob\ presents $\omega$ points in column $4$, labeling the first $d$ points assigned colors not in $C_2^R\cup C_3$ left and all other points right. Note that $C_4^L\cap(C_2^R\cup C_3)=\emptyset$.

\subsection*{Phase V (column 3)}
\bob\ presents $\omega-d$ additional points in column $3$, labeling the first $\max(0,c-h)$ points assigned colors in $C_2^R$ left and all other points right. Note that if $x\in P_5$ and $y\in P_4$, then $x$ and $y$ are adjacent if and only if $y\in P_4^L$. Also note that \alice\ must assign $\omega+d$ distinct colors to $P_3\cup P_4^L\cup P_5$ since $C_4^L\cap(C_2^R\cup C_3)=\emptyset$.

If fewer than $c$ colors from $C_2^R$ are assigned to column $3$, then 
\[
\left|C_2^R\cup C_3\cup C_4^L\cup C_5\right|\geq b+\omega+d+(c-1)\geq\omega+b,
\] 
and we are done. Hence, we may assume that $|C_2^R\cap (C_3\cup C_5^L)|\geq c$ and $|P_3\cup P_5^L|\leq d+c\leq a$.

\subsection*{Phase VI (column 2)}
\bob\ presents $b$ points in column $2$, labeling the first $c$ points assigned colors not in $C_2^R$ left and all other points right. Since points in $P_6$ and points in $P_3\cup P_5^L$ are adjacent, and 
\[|C_2^R\cap (C_3\cup C_5^L)|= h+\max\{0,c-h\}=\max\{h,c\}\geq c,\]
there are at most $b-c$ colors from $C_2^R$ in $C_6$. Therefore, $C_6^L\cap C_2^R=\emptyset$. 

\subsection*{Phase VII (column 1)}
\bob\ presents $a$ points in column $1$. Note that the neighbors of each point in $P_7$ from earlier phases are precisely the points in $P_2^R\cup P_1\cup P_6^L$. Since $C_2^R, C_1$ and $C_6^L$ are pairwise disjoint, 
\begin{align*}
|C_1\cup C_2^R\cup C_6^L\cup C_7|
    &= |C_1|+|C_2^R|+|C_6^L|+|C_7| \\
    &= a+b+c+a \\
    &= \omega+b \\
    &= \left\lfloor\frac{8\omega+1}{5}\right\rfloor.
\end{align*}

\subsection*{Clique number at most $\omega$}
Figure \ref{fig:strategy} shows all intersecting intervals and every clique in the resulting graph.

Any clique containing a point in $P_1$ is contained in
$P_1\cup P_6$ or $P_1\cup P_6^L\cup P_7$, both of which
have size at most $\omega$.

Any other clique is contained in a single column or in two
consecutive columns. Each column contains at most $\omega$
points. Moreover, any clique meeting two consecutive columns
is contained in one of the following sets:
\[
P_2^R\cup P_7,\qquad
P_7\cup P_6^L,\qquad
P_6\cup P_3\cup P_5^L,\qquad
P_5\cup P_4^L.
\]
Their sizes are at most $a+b$, $a+c$, $b+d+c$, and
$\omega$, respectively. Since $d+c\leq a$ and
$a+b=\omega$, the result follows.


\section*{Use of AI tools}
The author used ChatGPT (OpenAI) to assist in checking proofs, optimizing thresholds, preparing figures, and
editing the manuscript. The author takes full
responsibility for the content of this paper.


\bibliographystyle{alpha}
\bibliography{semi}

@article {survey,
    AUTHOR = {Bosek, Bart{\l}omiej and Felsner, Stefan and Kloch, Kamil and
              Krawczyk, Tomasz and Matecki, Grzegorz and Micek, Piotr},
     TITLE = {On-line chain partitions of orders: a survey},
   JOURNAL = {Order},
  FJOURNAL = {Order. A Journal on the Theory of Ordered Sets and its
              Applications},
    VOLUME = {29},
      YEAR = {2012},
    NUMBER = {1},
     PAGES = {49--73},
      ISSN = {0167-8094},
   MRCLASS = {91A46 (05C57 06A07)},
  MRNUMBER = {2948748},
       DOI = {10.1007/s11083-011-9197-1},
       URL = {https://doi.org/10.1007/s11083-011-9197-1},
}

@article {bir-cur-24,
    AUTHOR = {Bir\'{o}, Csaba and Curbelo, Israel R.},
     TITLE = {Improved lower bound on the on-line chain partitioning of
              semi-orders with representation},
   JOURNAL = {Discrete Math.},
  FJOURNAL = {Discrete Mathematics},
    VOLUME = {346},
      YEAR = {2023},
    NUMBER = {12},
     PAGES = {Paper No. 113656, 7},
      ISSN = {0012-365X,1872-681X},
   MRCLASS = {68W27 (06A07)},
  MRNUMBER = {4630257},
       DOI = {10.1016/j.disc.2023.113656},
       URL = {https://doi.org/10.1016/j.disc.2023.113656},
}

@article{cur-mal-25,
    title      = {On the on-line coloring of unit interval graphs with proper interval representation},
    author     = {Israel R. Curbelo and Hannah R. Malko},
    url        = {https://dmtcs.episciences.org/14088},
    doi        = {10.46298/dmtcs.14088},
    journal    = {Discrete Mathematics \& Theoretical Computer Science},
    issn       = {1365-8050},
    volume     = {vol. 27:2},
    issuetitle = {Combinatorics},
    eid        = 4,
    year       = {2025},
    month      = {Feb},
}

@incollection {eps-lev-05,
    AUTHOR = {Epstein, Leah and Levy, Meital},
     TITLE = {Online interval coloring and variants},
 BOOKTITLE = {Automata, languages and programming},
    SERIES = {Lecture Notes in Comput. Sci.},
    VOLUME = {3580},
     PAGES = {602--613},
 PUBLISHER = {Springer, Berlin},
      YEAR = {2005},
   MRCLASS = {68W40 (68M10)},
  MRNUMBER = {2184664},
       DOI = {10.1007/11523468\_49},
       URL = {https://doi.org/10.1007/11523468_49},
}

@article {kie-smi-16,
    AUTHOR = {Kierstead, H. A. and Smith, David A. and Trotter, W. T.},
     TITLE = {First-fit coloring on interval graphs has performance ratio at
              least 5},
   JOURNAL = {European J. Combin.},
  FJOURNAL = {European Journal of Combinatorics},
    VOLUME = {51},
      YEAR = {2016},
     PAGES = {236--254},
      ISSN = {0195-6698},
   MRCLASS = {05C15 (05C62)},
  MRNUMBER = {3398852},
MRREVIEWER = {Van Bang Le},
       DOI = {10.1016/j.ejc.2015.05.015},
       URL = {https://doi-org.echo.louisville.edu/10.1016/j.ejc.2015.05.015},
}

@article {kie-tro-81,
    AUTHOR = {Kierstead, Henry A. and Trotter, Jr., William T.},
     TITLE = {An extremal problem in recursive combinatorics},
   JOURNAL = {Congr. Numer.},
  FJOURNAL = {Congressus Numerantium. A Conference Journal on Numerical
              Themes},
    VOLUME = {33},
      YEAR = {1981},
     PAGES = {143--153},
      ISSN = {0384-9864},
   MRCLASS = {06A10 (03D45 04A05 05A20)},
  MRNUMBER = {681909},
MRREVIEWER = {James H. Schmerl},
}

@article {chr-slu-88,
    AUTHOR = {Chrobak, Marek and \'{S}lusarek, Maciej},
     TITLE = {On some packing problem related to dynamic storage allocation},
   JOURNAL = {RAIRO Inform. Th\'{e}or. Appl.},
  FJOURNAL = {RAIRO Informatique Th\'{e}orique et Applications},
    VOLUME = {22},
      YEAR = {1988},
    NUMBER = {4},
     PAGES = {487--499},
      ISSN = {0296-1598},
   MRCLASS = {68Q20 (68N25 90B05)},
  MRNUMBER = {984588},
}

@misc{mag-26,
  author        = {Sajad Faghfoor Maghrebi},
  title         = {{First-Fit} Uses Fewer Than
                   {$(3+2\sqrt{2})\omega$} Colors on
                   Nonempty Interval Graphs},
  year          = {2026},
  eprint        = {2612.35875},
  archivePrefix = {arXiv},
  primaryClass  = {cs.DS},
  doi           = {10.48550/arXiv.2612.35875},
  note          = {arXiv:2612.35875},
  url           = {https://arxiv.org/abs/2612.35875}
}

@phdthesis{mic-08,
  author = {Micek, Piotr},
  title = {On-line chain partitioning of semi-orders},
  school = {Jagiellonian University},
  address = {Krak\'ow},
  year = {2008},
  url = {https://piotrmicek.staff.tcs.uj.edu.pl/pubs/PhD-Thesis/Piotr-Micek-PhD.pdf}
}
\label{sec:biblio}


\end{document}